\documentclass[11pt,pdftex]{amsart}
\usepackage{amssymb}
\usepackage{amscd}
\usepackage{comment}
\usepackage{tikz}
	\usetikzlibrary {arrows.meta}
	\usetikzlibrary {bending}
	\usetikzlibrary{calc}
\usepackage{tikz-cd}
\usepackage{mathrsfs}
\usepackage{braket}
\usepackage{graphicx}
\newtheorem{dfn}[equation]{Definition}
\newtheorem{prop}[equation]{Proposition}
\newtheorem{thm}[equation]{Theorem}
\newtheorem{cor}[equation]{Corollary}
\newtheorem{lem}[equation]{Lemma}
\newtheorem{rmk}[equation]{Remark}
\newtheorem{asmp}[equation]{Assumption}

\numberwithin{equation}{section}
\newcommand{\Z}{\mathbb{Z}}
\newcommand{\Q}{\mathbb{Q}}

\newcommand{\Qbar}{\overline{\mathbb{Q}}}
\newcommand{\Gal}{{\mathrm{Gal}}}
\newcommand{\Hom}{\mathrm{Hom}}

\newcommand{\Pic}{\mathrm{Pic}}
\newcommand{\Aut}{{\mathrm{Aut}}}
\newcommand{\ord}{\mathrm{ord}}
\newcommand{\coker}{\mathrm{coker}}
\newcommand{\rank}{\mathrm{rank}}
\newcommand{\inc}{\mathrm{inc}}
\newcommand{\im}{\mathrm{im}}

\newcommand{\tr}{\mathrm{tr}}
\newcommand{\pd}{\mathrm{pd}}
\newcommand{\fin}{\mathrm{fin}}
\DeclareMathOperator{\charideal}{char}

\newcommand{\I}{\mathcal{I}}
\newcommand{\A}{\mathcal{A}}
\newcommand{\E}{\mathcal{E}}
\renewcommand{\L}{\mathcal{L}}
\newcommand{\K}{\mathcal{K}}
\newcommand{\G}{\mathcal{G}}
\newcommand{\X}{\mathcal{X}}
\newcommand{\Y}{\mathcal{Y}}
\newcommand{\calR}{\mathcal{R}}
\newcommand{\calBF}{\mathcal{BF}}

\newcommand{\CG}[1]{{\widehat{#1}}}
\newcommand{\BF}{\mathrm{BF}}
\newcommand{\BFtors}[1]{{\mathrm{BF}({#1})_{\mathrm{tors}}}}
\newcommand{\muBF}{\mu_{\mathrm{BF}}}
\newcommand{\lambdaBF}{\lambda_{\mathrm{BF}}}
\newcommand{\Mbar}{\overline{M}}
\newcommand{\af}{{\alpha\circ f}}
\newcommand{\ba}{{\beta\times\alpha}}

\title[Iwasawa-type and Kida-type formulas for Bowen--Franks groups]
{Iwasawa-type asymptotic formula and Kida-type formula for Bowen--Franks groups}
\author{Takuya Murakami}
\address{Osaka Metropolitan University, Department of Mathematics,
3-3-138 Sugimoto, Sumiyoshi-ku, Osaka, 558-8585, Japan}
\address{Osaka Prefectural Yamada Senior High School,
3-28-1 Yamadahigashi, Suita-shi, Osaka, 565-0821, Japan}
\email{takuyamurakami.jp@gmail.com}
\date{}
\begin{document}
\begin{abstract}
For a $\Z_p$-covering of strongly connected finite digraphs,
we prove an analogue of Iwasawa's asymptotic class number formula
for the torsion subgroups
of the Bowen--Franks groups.
We also prove an analogue of Kida's formula.
\end{abstract}
\maketitle
\tableofcontents
\section{Introduction}\label{Intro}
\subsection{Background}\label{Intro_Background}
In the theory of undirected graphs,
Iwasawa-type asymptotic formulas have been actively studied
in recent years.
Fix a rational prime $p$ and
a positive integer $d$.
Let
$$
X=X_0\gets X_1\gets X_2\gets\cdots
$$
be an unramified or branched $\Z_p^d$-covering of
connected finite undirected graphs.
These formulas concern the asymptotic behavior of
the $p$-adic valuation $\ord_p(\kappa(X_n))$,
where $\kappa(X_n)$ is the number of spanning trees of $X_n$.
By Kirchhoff's theorem,
$\kappa(X_n)$ is equal to
the cardinality of
the degree-zero Picard group $\Pic^0(X_n)$
of $X_n$.
For the history of how these results have been generalized,
we refer the reader to \cite[Subsection~1.1]{K2606}.
We briefly review the case $d=1$,
which is closely related to the present paper.
For unramified $\Z_p$-coverings,
the asymptotic formula takes the form
$$
\ord_p(\kappa(X_n))=\lambda n+\mu p^n+\nu
$$
for all sufficiently large $n$,
where $\mu$ and $\lambda$ are nonnegative integers
and $\nu$ is an integer.
Gonet \cite{G22} proved this formula using
the structure theorem for
finitely generated Iwasawa modules.
McGown and Valli\`eres \cite{MVIII} gave
another proof using the Ihara zeta function
and Artin--Ihara $L$-functions.
For branched $\Z_p$-coverings,
Gambheera and Valli\`eres gave
proofs using these respective methods
in \cite{GV24} and \cite{GV25}.
In addition, for a rational prime $\ell\ne p$ and
unramified $\Z_p$-coverings,
an asymptotic formula for
$\ord_\ell(\kappa(X_n))$ was proved in \cite{LV23}.
A distinctive feature of this case is that
the $\lambda$-invariant does not appear in the formula.

In the theory of directed graphs,
the degree-zero Picard group can also be defined.
Let $(X_n)_{n\geq0}$ be a $\Z_p^d$-covering
of strongly connected finite digraphs
for a fixed rational prime $p$ and a positive integer $d$.
For a rational prime $\ell\ne p$,
Lei and M\"uller \cite[Theorem~6.7]{LM26}
proved that
\begin{equation}\label{eq_intro_LM26}
\ord_\ell(\#\Pic^0(X_n))=p^{nd}\mu_\ell+O(p^{(d-1)n}),
\end{equation}
where $\mu_\ell$ denotes an invariant associated with
the $\Z_p^d$-covering $(X_n)_{n\geq0}$ and
the prime $\ell$.
By \cite[Remark~2.6]{LM26},
the rank of $\Pic(X_n)$ is one,
as in the case of undirected graphs.
Another important object of study
in the theory of directed graphs
is the Bowen--Franks group $\BF(X_n)$.
Roughly speaking, it is obtained by replacing
the degree matrix in the definition of the Picard group
with the identity matrix.
The Bowen--Franks group need not have rank one.
There are also studies that
construct graphs $Y$ for which
$\#\BFtors{Y}$ is related to
the minus class number of a number field
(see \cite{LMV,M26}).
In \cite[Theorem~6.7]{LM26},
a formula of the same form as \eqref{eq_intro_LM26}
for $\ord_\ell(\#\BFtors{X_n})$
was also proved
under a hypothesis that
ensures the rank of $\BF(X_n)$ is constant for
all sufficiently large $n$.
Lei and M\"uller \cite[Section~1]{LM26} also note that
the method of Cuoco and Monsky \cite{CM81},
which uses Iwasawa modules,
can be adapted to study the case $p=\ell$.

Their remark led us to ask whether
zeta functions could also be used to study
the asymptotic behavior of 
$\ord_p(\#\BFtors{X_n})$
when $d=1$.
The formula in \cite[Theorem~2.6]{LMV} expresses,
under a certain hypothesis,
the leading coefficient $g_{X_n}^*(1)$ of
the inverse of the Bowen--Lanford zeta function at $u=1$
as the product of $\#\BFtors{X_n}$ and 
an additional factor.
Following the approach of \cite{GV25},
we determine $\ord_p(g_{X_n}^*(1))$
for all sufficiently large $n$.
When the base graph is a bouquet,
the method of \cite[Appendix~B]{LMV} can be used
to determine the growth of
the $p$-adic valuation of the additional factor.
In Subsection~\ref{Subsection_m(X)},
we develop a method that also applies to general base graphs.
This method leads to our definition of the $\lambda$-invariant
for the Bowen--Franks groups in a $\Z_p$-covering.

Kida-type formulas have also been studied
in the theory of undirected graphs.
Results are known for both unramified and branched
$\Z_p$-coverings.
For details on these results,
we refer the reader to \cite[Subsection~1.2]{K2606}.
Following \cite{RV25},
we first note that a similar setting for Kida-type formulas
can be established for directed graphs.
We then prove a Kida-type formula in this setting
using a result of Kataoka \cite[Proposition~2.1]{K24}.
\subsection{Main results}\label{Intro_MainResult}
Fix a rational prime $p$.
We consider a $\Z_p$-covering
\begin{equation}\label{eq_intro_Z_p-cov}
X=X_0\gets X_1\gets X_2\gets\cdots
\end{equation}
of strongly connected finite directed graphs.
For each $n\geq0$, 
we define the defect $\delta_{X_n}$ to be
the difference between
the algebraic and geometric multiplicities
at the eigenvalue one
of the adjacency matrix $A_{X_n}$.
\emph{Throughout this paper,
we assume that $\delta_{X_n}=0$ for all $n\geq0$.}

\subsubsection{Iwasawa-type asymptotic formula}\label{subsub_Iwasawa}
We set $\Lambda:=\Z_p[[T]]$.
Let $\gamma_\alpha(u)\in\Lambda[u]$ be the inverse of the
equivariant zeta function
associated with the $\Z_p$-covering \eqref{eq_intro_Z_p-cov},
and let $r_\alpha$ denote
its order of vanishing at $u=1$
(see Definition~\ref{dfn_gamma_alpha}).
Here $\alpha$ is a map associated with
the $\Z_p$-covering \eqref{eq_intro_Z_p-cov}, called a voltage assignment.
Assuming $r_\alpha=0$,
we can show that the rank of the Bowen--Franks group
$\BF(X_n)$ of $X_n$ is constant for all sufficiently large $n$.
We denote this stable value by $r$.

Under the assumption $r_\alpha=0$,
we define the Iwasawa $\mu$- and $\lambda$-invariants for
the Bowen--Franks groups by
$$
\muBF=\mu(\gamma_\alpha(1))
\quad\text{and}\quad
\lambdaBF=\lambda(\gamma_\alpha(1))-r,
$$
where $\mu(\gamma_\alpha(1))$ and $\lambda(\gamma_\alpha(1))$
are the Iwasawa invariants defined in the usual way
for the nonzero element $\gamma_\alpha(1)$ of $\Lambda$
(see Definitions~\ref{dfn_Iwa_invs} and \ref{dfn_Iw_inv_for_BF}).
The following theorem is an analogue
of Iwasawa's asymptotic class number formula
for the torsion subgroups of the Bowen--Franks groups.
\begin{thm}\label{thm_intro_Iwasawa}
Consider the $\Z_p$-covering \eqref{eq_intro_Z_p-cov} of
strongly connected finite directed graphs.
We assume that $r_\alpha=0$ and
$\delta_{X_n}=0$ for all $n\geq0$.
Then, there exists an integer $\nu$ such that,
for some $N$ and all $n\geq N$,
$$
\ord_p(\#\BFtors{X_n})=\lambdaBF\cdot n+\muBF\cdot p^n+\nu.
$$
\end{thm}
We give two proofs of this theorem.
The first proof uses the following remarkable result of
Lei, M\"uller, and Valli\`eres \cite[Theorem~2.6]{LMV}:
For all $n\geq0$,
there exists a nonzero integer $m(X_n)$
such that
$$
g_{X_n}^*(1)=m(X_n)\cdot\#\BFtors{X_n},
$$
where $g_{X_n}^*(1)$ denotes
the leading coefficient
in the Taylor expansion at $u=1$
of the inverse Bowen--Lanford zeta function 
$g_{X_n}(u)\in\Z[u]$
(see Definition~\ref{dfn_g_X}).
The asymptotic behavior of $\ord_p(g_{X_n}^*(1))$
can be determined by the same method as that
used for multigraphs in \cite{GV25}.
This is Proposition~\ref{prop_g_X_n^*}.

The new ingredient in our argument is
the determination of the asymptotic behavior of $m(X_n)$.
More precisely,
we show that, for all $n\geq N$,
there is an exact sequence of $\Z$-modules
$$
0\to\Z^r/p^{n-N}\Z^r\to\calR(X_n)\to\calR(X_N)\to0,
$$
where $\calR(X_n)$ is the torsion $\Z$-module defined in
\cite[Subsection~2.3]{LMV},
with $\#\calR(X_n)=|m(X_n)|$.
This exact sequence allows us to determine
the asymptotic behavior of $m(X_n)$.
This is Proposition~\ref{prop_m(X_n)}.
See also Proposition~\ref{prop_exact_seq_of_m(X)}.

The second proof is inspired by
the method in Kataoka's recent preprint \cite{K2610}.
More precisely,
we construct the following exact sequence of
finitely generated torsion $\Lambda$-modules,
which is a directed graph analogue of the exact sequence
in \cite[Proposition~5.7]{K2610}:
$$
0\to\omega_n\Y\to\X\to A_n\to0,
$$
where
$A_n:=\Z_p\otimes_\Z\BFtors{X_n}$, and
the modules $\X$ and $\omega_n\Y$ are
finitely generated torsion $\Lambda$-modules
constructed from the $\Z_p$-covering \eqref{eq_intro_Z_p-cov}.
We refer the reader to Subsection~\ref{Subsection_alg_Iwasawa_proof}.
Using this exact sequence
and following \cite[Subsection~5.3]{K2610},
we complete the proof of Theorem~\ref{thm_intro_Iwasawa}.

\subsubsection{Kida-type formula}\label{subsub_Kida}
We consider a $\Z_p$-covering
\eqref{eq_intro_Z_p-cov}
of strongly connected finite directed graphs.
Let $f:Y\to X$ be a Galois cover whose
Galois group $\Gal(Y/X)$ is a finite $p$-group.
Following \cite[Section~3]{RV25},
we define $Y_1$ by the following pullback diagram:
$$
\begin{tikzcd}
Y \arrow[d, "f"]& Y_1 \arrow[l,""]\arrow[d, ""]\\
X & X_1. \arrow[l,"p_1"]
\end{tikzcd}
$$
Iterating this construction
gives a sequence of covers
\begin{equation}\label{eq_intro_Z_p-cov_Y}
Y=Y_0\gets Y_1\gets Y_2\gets\cdots.
\end{equation}
If $Y_n$ is strongly connected for each $n>0$,
then this sequence forms a $\Z_p$-covering
(see Subsection~\ref{Subsection_Kida_setting} for details).
Let $\eta$ be a voltage assignment associated with
the $\Z_p$-covering \eqref{eq_intro_Z_p-cov_Y}.
Under the assumption
$r_\alpha=r_\eta=0$,
let
$$
(\muBF(X),\lambdaBF(X))
\quad\text{and}\quad 
(\muBF(Y),\lambdaBF(Y))
$$
be the Iwasawa invariants for the Bowen--Franks groups
of $X$ and $Y$ respectively.
\begin{rmk}\label{rmk_intro}
Strictly speaking,
the $\mu$-invariants $\muBF(X)$ and $\muBF(Y)$
can be defined without assuming $r_\alpha=r_\eta=0$
(see Definitions~\ref{dfn_F_alpha} and~\ref{dfn_Iw_inv_for_BF}).
These assumptions are needed to define
the $\lambdaBF$-invariants,
since otherwise the ranks of the Bowen--Franks groups
need not stabilize.
However, $r_\alpha=0$ and $\muBF(X)=0$
imply $r_\eta=0$,
so the assumption $r_\eta=0$ is unnecessary
in the following theorem.
\end{rmk}
The following theorem is an analogue
of Kida's formula
for the torsion subgroups of the Bowen--Franks groups.
\begin{thm}\label{thm_intro_Kida}
Let $f:Y\to X$ be a Galois cover whose
Galois group $\Gal(Y/X)$ is a $p$-group.
Consider the $\Z_p$-coverings
\eqref{eq_intro_Z_p-cov} and \eqref{eq_intro_Z_p-cov_Y} of
strongly connected finite directed graphs.
We assume that $r_\alpha=0$ and
$\delta_{X_n}=\delta_{Y_n}=0$ for all $n\geq0$.
Then, the following assertions hold.
\begin{enumerate}
\item We have
$\muBF(X)=0$ if and only if $\muBF(Y)=0$.
\item 
If the equivalent conditions in (1) hold,
then we have
$$
\lambdaBF(Y) + r(Y)
=(\#\Gal(Y/X))(\lambdaBF(X)+r(X)),
$$
where $r(X)$ and $r(Y)$ are the stable ranks of
the Bowen--Franks groups for $X_n$ and $Y_n$
respectively.
\end{enumerate}
\end{thm}
The proof uses Kataoka's result \cite[Proposition~2.1]{K24}
concerning the Iwasawa invariants of
finitely generated $\Lambda[\Gal(Y/X)]$-modules.
The assertion of this proposition
has the same form as Theorem~\ref{thm_intro_Kida}.
Thus, it suffices to find a suitable
$\Lambda[\Gal(Y/X)]$-module $M$
in our directed graph setting.
Such a module is given by
$$
M:=\coker(I_d-A_\ba:\Lambda[\Gal(Y/X)]^d\to\Lambda[\Gal(Y/X)]^d),
$$
where $I_d$ denotes the identity matrix of size $d:=\# V_X$,
and $A_\ba$ denotes the adjacency matrix
associated with the voltage assignment $\beta\times\alpha$
arising from the voltage assignment $\beta$
associated with the cover $Y\to X$ and
the $\Z_p$-covering \eqref{eq_intro_Z_p-cov}
(see Definition~\ref{dfn_of_gamma_ap_ba} for details).
\subsection{Acknowledgments}\label{Intro_Acknowledgments}
The author would like to deeply thank
Professor Takamichi Sano
for his many valuable suggestions and helpful advice.
He would also like to thank
Kensho Okano
for many stimulating discussions.
\section{Digraphs}\label{Section_Digraphs}
In Subsections~\ref{Subsection_BF_zeta}
and~\ref{Subsection_Gal_covers},
we briefly review some basic properties of directed graphs
(digraphs, for short) following \cite{LM26} and \cite{LMV}.
Next, in Subsection~\ref{Subsection_m(X)},
we study the quantity $m(X)$,
which arises naturally in the study of
Bowen--Franks groups.

A digraph $X=(V_X,E_X)$ consists of
a set of vertices $V_X$ and
a set of directed edges $E_X$
with an incidence map
$$
\inc:E_X\to V_X\times V_X
\quad;\quad
e\mapsto(o(e),t(e)),
$$
where $o(e)$ and $t(e)$ are called
the origin and the terminal vertex of $e\in E_X$ respectively.
A digraph $X$ is said to be finite
if both $V_X$ and $E_X$ are finite sets.
For each vertex $v\in V_X$,
we set
$$
E_{X,v}^o:=\{e\in E_X\mid o(e)=v\}
\quad\text{and}\quad
E_{X,v}^t:=\{e\in E_X\mid t(e)=v\}.
$$
A directed path $c=e_1\cdots e_m$ in $X$ consists of
a finite sequence of directed edges $e_i\in E_X$
satisfying $t(e_i)=o(e_{i+1})$ for $i=1,\ldots,m-1$,
and we set $o(c):=o(e_1)$ and $t(c):=t(e_m)$.
A directed path $c$ is said to be a directed cycle
if $o(c)=t(c)$.
A digraph $X$ is said to be strongly connected
if for any two vertices $u$ and $v$,
there exists a directed path $c$ in $X$
such that $o(c)=u$ and $t(c)=v$.

Let $X=(V_X,E_X)$ and $Y=(V_Y,E_Y)$ be digraphs.
A morphism $f:Y\to X$ consists of maps
$f_V:V_Y\to V_X$ and $f_E:E_Y\to E_X$ satisfying
$$f_V(o(\varepsilon))=o(f_E(\varepsilon))
\quad\text{and}\quad
f_V(t(\varepsilon))=t(f_E(\varepsilon))
$$
for each $\varepsilon\in E_Y$.
We also denote both $f_V$ and $f_E$ simply by $f$.
A morphism $f:Y\to X$ of digraphs is said to be an isomorphism
if both $f_V$ and $f_E$ are bijections.
The group of automorphisms of a digraph $Y$ is
denoted by $\Aut(Y)$.
\subsection{Bowen--Franks groups and zeta functions}\label{Subsection_BF_zeta}%
Throughout this subsection,
let $X$ be a strongly connected finite digraph
with $V_X=\{v_1,\ldots,v_d\}$.
For a ring $R$, let $M_d(R)$ denote
the ring of $d\times d$ matrices with entries in $R$.
\begin{dfn}\label{dfn_g_X}
The adjacency matrix $A_X=(a(X)_{i,j})\in M_d(\Z)$
is defined by
$$
a(X)_{i,j}:=\sum_{\substack{e\in E_X\\\inc(e)=(v_j,v_i)}}1.
$$
We denote the inverse of the Bowen--Lanford zeta function
(see \cite[$\S$2.2]{LMV}) by 
$$
g_X(u):=\det(I_d-uA_X) \in\Z[u],
$$
where $I_d$ denotes the identity matrix in $M_d(\Z)$.
We denote by
$$
r_X:=\ord_{u=1}(g_X(u))
$$
the algebraic multiplicity at the eigenvalue one of $A_X$.
\end{dfn}
Let $\E(A_X)$ be the multiset of eigenvalues of $A_X$.
By Definition~\ref{dfn_g_X}, we have
$$
r_X=\#\{\varepsilon\in\E(A_X)\mid\varepsilon=1\}.
$$
Therefore, we have
$$
g_X^*(1):=\lim_{u\to1}
\frac{g_X(u)}{(u-1)^{r_X}}
=(-1)^{r_X}
\prod_{\substack{\varepsilon\in\E(A_X)\\\varepsilon\ne1}}
(1-\varepsilon).
$$
\begin{dfn}[{\cite[Definition~2.1]{LMV}}]\label{dfn_BFgroup}
Let $\Z V_X$ be the free abelian group on $V_X$.
We define the Bowen--Franks operator of $X$
by
$$
\mathcal{BF}_X:=\I_X-\A_X,
$$
where $\I_X$ and $\A_X$
are the operators on $\Z V_X$
corresponding to the matrices $I_d$ and $A_X$ respectively.
Then, the Bowen--Franks group of $X$
is defined by
$$
\BF(X):=\coker(\mathcal{BF}_X).
$$
\end{dfn}
Following \cite[Definition~7.1]{LM26},
we define the defect of $X$ by
$$
\delta_X:=r_X-\rank_\Z(\BF(X))\geq0,
$$
which is the difference between
the algebraic and geometric multiplicities
at the eigenvalue one of $A_X$.
The following formula is essential to our first proof
of Theorem~\ref{thm_intro_Iwasawa}.
\begin{thm}[{\cite[Theorem 2.6]{LMV}}]\label{thm_LMV2.6}
Let $X$ be a strongly connected finite digraph.
If $\delta_X=0$, then there exists a nonzero integer $m(X)$ such that
$$
g_X^*(1)=m(X)\cdot\#\BFtors{X}.
$$
\end{thm}
We now consider the equivariant setting.
Let $\G$ be a commutative group.
Let $\alpha:E_X\to\G$ be a voltage assignment,
which is simply a map.
\begin{dfn}\label{dfn_gamma_alpha}
For a voltage assignment $\alpha:E_X\to \G$,
the matrix $A_\alpha=(a(X,\alpha)_{i,j})\in M_d(\Z[\G])$
is defined by
$$
a(X,\alpha)_{i,j}:=\sum_{\substack{e\in E_X\\\inc(e)=(v_j,v_i)}}\alpha(e).
$$
We denote the inverse of the equivariant zeta function
(see \cite[$\S$3.3]{LMV}) by 
$$
\gamma_\alpha(u):=\det(I_d-uA_\alpha) \in\Z[\G][u].
$$
We set
$$
r_\alpha:=\ord_{u=1}(\gamma_\alpha(u)).
$$
\end{dfn}
For a finite-order character $\varphi$ of $\G$
with values in $\Qbar^\times$,
we denote the induced $\Z[u]$-ring homomorphism $\Z[\G][u]\to\Z[\varphi(\G)][u]$
by the same symbol $\varphi$.
We set 
$$
r_\varphi:=\ord_{u=1}(\varphi(\gamma_\alpha(u))).
$$
Note that $r_\varphi\geq r_\alpha$ in general,
and that for the trivial character $\varphi_0 $ of $\G$, 
we have $r_{\varphi_0}=r_X$
since $\varphi_0(A_\alpha)=A_X$.

\subsection{Galois covers and derived graphs}\label{Subsection_Gal_covers}%
\begin{dfn}[{\cite[Definition~2.12]{LMV}}]\label{dfn_covering}%
A morphism $f:Y\to X$ of digraphs is called a cover
if the following two conditions are satisfied:
\begin{enumerate}
\item
The map $f:V_Y\to V_X$ is surjective,
\item 
The morphism $f:Y\to X$ is locally bijective,
meaning that for every $w\in V_Y$,
the induced maps
$$
f|_{E_{Y,w}^o}:E_{Y,w}^o\to E_{X,f(w)}^o
\quad\text{and}\quad
f|_{E_{Y,w}^t}:E_{Y,w}^t\to E_{X,f(w)}^t
$$
are bijections.
\end{enumerate}
We also write $Y/X$ for the cover $f:Y\to X$,
when the map $f$ is understood from the context.
\end{dfn}
\begin{dfn}[{\cite[Definition~A.2]{LMV}}]\label{dfn_Gal_cov}
A cover $f:Y\to X$ of digraphs is called a Galois cover
if the following two conditions are satisfied:
\begin{enumerate}
\item
Both $X$ and $Y$ are strongly connected,
\item
The action of
$\Aut_f(Y/X):=\{\sigma\in\Aut(Y)\mid f\circ\sigma=f\}$
on each of the fibers $f^{-1}(v)$ is transitive for all $v\in V_X$.
\end{enumerate}
When $Y/X$ is a Galois cover, we write $\Gal(Y/X)$ instead of
$\Aut_f(Y/X)$.
\end{dfn}
Let $X$ be a strongly connected finite digraph.
Let $\G$ be a group and 
let $\alpha:E_X\to\G$ be a voltage assignment.
Let $Y:=X(\G,\alpha)$ be the derived graph
whose vertices and edges are defined by
$$
V_Y=V_X\times \G
\quad\text{and}\quad
E_Y=E_X\times \G
$$ respectively.
The incidence map $E_Y\to V_Y\times V_Y$
is given by
$$
o(e,\sigma)=(o(e),\sigma)
\quad\text{and}\quad
t(e,\sigma)=(t(e),\sigma\alpha(e))
$$
for $(e,\sigma)\in E_Y$ (see \cite[Subsection~4.1]{LMV}).
If $Y$ is strongly connected,
then the cover $f:Y=X(\G,\alpha)\to X$ defined by
$$
f_V:V_Y\to V_X\ ;\ (v,\sigma)\mapsto v
\quad\text{and}\quad
f_E:E_Y\to E_X\ ;\ (e,\sigma)\mapsto e,
$$
is a Galois cover with Galois group $\G=\Gal(Y/X)$
by \cite[Proposition~4.2]{LMV}.

\begin{thm}[{\cite[Theorem~3.13]{LMV}}]\label{thm_LMV3.13}
Let $X$ and $Y=X(\G,\alpha)$ be as above.
If $\G$ is a finite abelian group,
then we have a decomposition
$$
g_Y(u)=\prod_{\varphi\in\CG{\G}}\varphi(\gamma_\alpha(u)),
$$
where we denote by $\CG{\G}:=\Hom(\G,\Qbar^\times)$
the character group of $\G$.
\end{thm}
\subsection{Study of $m(X)$}\label{Subsection_m(X)}%
Let $X$ be a strongly connected finite digraph with $\delta_X=0$.
In this subsection,
we study the quantity $m(X)$
appearing in Theorem~\ref{thm_LMV2.6}. 
More precisely,
our goal is to prove Proposition~\ref{prop_exact_seq_of_m(X)}.

Consider the Bowen--Franks operator
$\calBF_X:\Z V_X\to \Z V_X$ and
its base change $\calBF_{X,\Q}$ to $\Q$.
Let $\L(X)=\Z V_X\cap\im(\calBF_{X,\Q})$ 
be the saturation of $\im(\calBF_X)$
in $\Z V_X\cong\Z^{\# V_X}$.
In \cite[Definition~2.10]{LMV},
the $\Z$-module $\calR(X)$
is defined by
\begin{equation}\label{eq_R(X)}
\calR(X):=\calBF_X(\Z V_X)/\calBF_X(\L(X)).
\end{equation}
By \cite[Theorem~2.11]{LMV},
this module is finite and has order $|m(X)|$.
We set $\K(X)=\ker(\calBF_X)$.
Note that $\K(X)$ is already saturated.
It is easy to see that
$\calBF_X$ induces an isomorphism
$$
\Z V_X/(\L(X)+\K(X))\xrightarrow{\sim}\calR(X).
$$

Let $Y$ be a strongly connected finite digraph with $\delta_Y=0$.
Let $f:Y\to X$ be a cover of digraphs.
We also denote the induced map $\Z V_Y\to\Z V_X$ by $f$.
We define the transfer map associated with $f$.
\begin{dfn}\label{dfn_transfer_map}
We define the transfer map 
$\tr_f:\Z V_X\to \Z V_Y$
associated with a cover $f:Y\to X$ by
$$
v\mapsto \tr_f(v)=\sum_{w\in f^{-1}(v)}w.
$$
\end{dfn}
\begin{lem}\label{lem_comm_tr_BF}
We have $\tr_f\circ\calBF_X=\calBF_Y\circ\tr_f$.
\end{lem}
\begin{proof}
It suffices to show that
$\tr_f\circ\A_X=\A_Y\circ\tr_f$.
For each $v\in V_X$, we have
$$
\A_Y(\tr_f(v))
=\A_Y\left(\sum_{w\in f^{-1}(v)}w\right)
=\sum_{w\in f^{-1}(v)}\ \sum_{\varepsilon\in E_{Y,w}^o}t(\varepsilon).
$$
On the other hand, we have
$$
\tr_f(\A_X(v))
=\tr_f\left(\sum_{e\in E_{X,v}^o}t(e)\right)
=\sum_{e\in E_{X,v}^o}\ \sum_{w'\in f^{-1}(t(e))}w'.
$$
By Definition~\ref{dfn_covering},
for each $w\in f^{-1}(v)$,
the map $f$ induces a bijection
between $E_{Y,w}^o$ and $E_{X,v}^o$.
Moreover, for each $e\in E^o_{X,v}$,
the lifts of $e$ induce a bijection
between $f^{-1}(v)$ and $f^{-1}(t(e))$.
Thus, the claim follows.
\end{proof}
For a positive integer $q$,
a cover $f:Y\to X$ is called $q$-sheeted
if $\# f^{-1}(v)=q$ for every $v\in V_X$.
Note that if $f$ is a $q$-sheeted cover,
then
\begin{equation}\label{eq_qid}
f\circ\tr_f=q\cdot \mathrm{id}_{\Z V_X}.
\end{equation}
\begin{prop}\label{prop_exact_seq_of_m(X)}
Let $f:Y\to X$ be a $q$-sheeted cover of strongly connected finite digraphs with $\delta_Y=\delta_X=0$.
We assume that $r_Y=r_X=:r$.
Then, we have an exact sequence of $\Z$-modules
$$
0\to\K(X)/q\K(X)\to\calR(Y)\xrightarrow{f}\calR(X)\to0.
$$
In particular, since $\K(X)$ is a free $\Z$-module of rank $r$,
we have
$$
|m(Y)|=q^r\cdot|m(X)|.
$$
\end{prop}
\begin{proof}
First, we show that $f$ induces an isomorphism
\begin{equation}\label{eq_ZV/L}
\Z V_Y/\L(Y)\to\Z V_X/\L(X).
\end{equation}
By \cite[Lemma~2.13]{LMV},
we have $f\circ\calBF_Y=\calBF_X\circ f$.
Combining this with the surjectivity of
$f:\Z V_Y\to\Z V_X$,
we obtain
$f(\L(Y))\subset\L(X)$.
Therefore, \eqref{eq_ZV/L} is well-defined and surjective.
By assumption,
we have
$$
\rank_\Z(\L(X))=\dim_\Q(\im\calBF_{X,\Q})=\# V_X-r,
$$
and the same equality holds for $Y$.
Hence,
the quotients
$\Z V_Y/\L(Y)$ and $\Z V_X/\L(X)$
are free $\Z$-modules of the same rank.
This proves the first claim.

Second, we show that 
\begin{equation}\label{eq_fK=qK}
f(\K(Y))=q\cdot\K(X).
\end{equation}
By Lemma~\ref{lem_comm_tr_BF},
we have
$\tr_f(\K(X))\subset\K(Y)$.
By assumption,
$\K(X)$ and $\K(Y)$
have the same rank,
and $\tr_f$ is injective by \eqref{eq_qid}.
Hence
$\tr_f(\K(X))$ and $\K(Y)$
are free $\Z$-modules of the same rank.
Moreover, the fact that $\K(X)$ is saturated in $\Z V_X$
implies that 
$\tr_f(\K(X))$ is saturated in $\K(Y)$.
Therefore, $\tr_f(\K(X))=\K(Y)$.
Combining this with \eqref{eq_qid},
we obtain the second claim.

From \eqref{eq_ZV/L} and \eqref{eq_fK=qK},
$f$ induces an isomorphism
$$
\Z V_Y/(\L(Y)+\K(Y))\xrightarrow{\sim}
\Z V_X/(\L(X)+q\K(X)).
$$
Thus,
$f$ induces a surjective homomorphism
$\calR(Y)\to\calR(X)$,
given as follows:
\begin{equation}\label{eq_R(Y)toR(X)}
\begin{tikzcd}[column sep=1.5em, row sep=1.5em]
\calR(Y) \arrow[r, "\sim"] &
\Z V_Y/(\L(Y)+\K(Y)) \arrow[r, "f", "\sim"'] & 
\Z V_X/(\L(X)+q\K(X)) \arrow[d, two heads,  ""]
\\
& & \Z V_X/(\L(X)+\K(X)) \arrow[r,"\sim"] & \calR(X).
\end{tikzcd}
\end{equation}
Since $\delta_X=0$,
we have 
$\Q V_X=\im(\calBF_{X,\Q})\oplus\ker(\calBF_{X,\Q})$.
Hence $\L(X)\cap\K(X)=\{0\}$.
Therefore, 
the kernel of \eqref{eq_R(Y)toR(X)} is isomorphic to
$$
\frac{\L(X)+\K(X)}{\L(X)+q\K(X)}
\cong
\frac{\K(X)}{q\K(X)}.
$$
This completes the proof.
\end{proof}
\section{Iwasawa-type asymptotic formula}\label{Section_Iwasawa}%
In this section,
we prove an analogue of Iwasawa's asymptotic class number formula
for the torsion subgroups of the Bowen--Franks groups.
\subsection{$\Z_p$-coverings and Iwasawa invariants}\label{Subsection_Zp-cov_Iwainv}%
Let $X$ be a strongly connected finite digraph.
Fix a rational prime $p$ and
an embedding $\Qbar\hookrightarrow\Qbar_p$.
Let $\Gamma$ be a topological group isomorphic to $\Z_p$,
written multiplicatively.
Fix a topological generator $\gamma$ of $\Gamma$.
Let $\alpha:E_X\to\Gamma$ be a voltage assignment.
For each positive integer $n$,
we set $\Gamma_n:=\Gamma/\Gamma^{p^n}$.
We define $\alpha_n:E_X\to\Gamma_n$ by composing
the voltage assignment $\alpha$ with the natural projection $\Gamma\to\Gamma_n$.
Let $X_n:=X(\Gamma_n,\alpha_n)$ be the derived graph.
By \cite[Lemma~2.15]{LM26},
the condition that
$X_n$ is strongly connected for every $n$
is equivalent to the following assumption,
which we impose in what follows.
\begin{asmp}\label{asmp_alpha}
For every $v\in V_X$,
the values of $\alpha$ on the directed cycles passing through $v$
topologically generate $\Gamma$.
Here, for a cycle $c=e_1\cdots e_m$ in $X$,
we set  
$\alpha(c):=\alpha(e_1)\cdots\alpha(e_m)$.
\end{asmp}
Then, we can consider a $\Z_p$-covering of strongly connected finite digraphs:
$$X=X_0\gets X_1\gets X_2\gets\cdots,$$
that is,
for each $n\geq0$,
the composite cover $X_n\to X$
is a $\Z/p^n\Z$-cover.
See \cite[Definition~2.11]{LM26} for details.
In what follows,
we assume that the defect $\delta_{X_n}$ vanishes for every $n\geq0$,
that is, the algebraic and geometric multiplicities
at the eigenvalue one of the adjacency matrix $A_{X_n}$ coincide.
\begin{rmk}\label{rmk_Zp-cov}
By \cite[Lemma~2.12]{LM26},
for any $\Z_p$-covering $(X_n)$ of strongly connected digraphs,
there exists a voltage assignment $\alpha:E_X\to\Gamma$
such that $X_n\cong X(\Gamma_n,\alpha_n)$.
Thus, while we fixed a voltage assignment $\alpha$
satisfying Assumption~\ref{asmp_alpha} above,
we may instead start with a $\Z_p$-covering
of strongly connected digraphs
and choose a voltage assignment $\alpha$
associated with it.
See also \cite[Appendix~A]{LMV}.
\end{rmk}
We set $\Lambda:=\Z_p[[T]]$.
There is an injection
\begin{equation}\label{eq_Serre_embedding}
\Z[\Gamma]\hookrightarrow\Z_p[[\Gamma]]\xrightarrow{\sim}\Lambda
\quad;\quad
\gamma\mapsto 1+T,
\end{equation}
where the second map is the Serre isomorphism.
Throughout this paper, we often identify $\Z[\Gamma]$
with its image in $\Lambda$ via this injection.

Next, we define the Iwasawa invariants in the usual way.
\begin{dfn}\label{dfn_Iwa_invs}
For a nonzero power series
$F(T)=\sum_{i=0}^\infty a_iT^i\in\Lambda,$
we define the Iwasawa $\mu$-invariant by
$$
\mu(F):=\min\{\ord_p(a_i)\mid i\geq0\}
$$
and the Iwasawa $\lambda$-invariant by
$$
\lambda(F):=\min\{i\geq0\mid\ord_p(a_i)=\mu(F)\}.
$$
\end{dfn}
\begin{rmk}\label{rmk_Weierstrass_thm}
By the Weierstrass preparation theorem,
for a nonzero power series $F(T)\in\Lambda$,
there exist
a unit
$U(T)\in\Lambda^\times$
and
a distinguished polynomial
$P(T)\in\Z_p[T]$ of degree $\lambda(F)$
such that
$$
F(T) = p^{\mu(F)}U(T)P(T).
$$
We set
$$
N(F):=\min\{i>0\mid p^{i-1}(p-1)>\lambda(F)\}.
$$
For $i\geq N(F)$ and
each primitive $p^i$-th root of unity $\zeta$,
we have $F(\zeta-1)\ne0$.
Indeed,
it is easy to see that $U(\zeta-1)\ne0$.
Moreover, $P(\zeta-1)\ne0$
since the minimal polynomial of $\zeta-1$ over $\Q_p$
has degree $p^{i-1}(p-1)$,
which is greater than $\deg P=\lambda(F)$
by the definition of $N(F)$.
\end{rmk}
We set $\CG{\Gamma_n}:=\Hom(\Gamma_n,\Qbar_p^\times)$.
We denote by $\ord(\varphi)$ the order of $\varphi$.
The following lemma is the key to our first proof
of Theorem~\ref{thm_intro_Iwasawa}.
\begin{lem}[{\cite[Lemma~2.13]{GV25}}]\label{lem_keylemma}
For a nonzero power series $F(T)\in\Lambda$,
let $N(F)\in\Z$ be as defined in Remark~\ref{rmk_Weierstrass_thm}.
Then, there exists an integer $\nu$ such that,
for $n\geq N(F)$,
$$
\sum_{i=N(F)}^n\sum_{\substack{\varphi\in\CG{\Gamma_n}\\\ord(\varphi)=p^i}}
\ord_p(F(\varphi(\gamma)-1))
=\lambda(F)n+\mu(F)p^n+\nu.
$$
\end{lem}
\begin{proof}
The outer sum in \cite[Lemma~2.13]{GV25}
starts at $0$,
whereas ours starts at $N(F)$.
We use the argument given in the proof of Lemma~2.13
of the arXiv version of \cite{GV25}.
For each $i\geq N(F)$ and each
character $\varphi$ with $\ord(\varphi)=p^i$,
we have
$$
\ord_p(F(\varphi(\gamma)-1))
=\mu(F)+\frac{\lambda(F)}{p^{i-1}(p-1)}.
$$
The result follows by summing over $\varphi$ and $i$.
\end{proof}
\subsection{First proof of the Iwasawa-type formula}\label{Subsection_anal_Iwasawa_proof}%
In this subsection,
we retain the notation and assumptions
of the preceding subsection.
By Theorem~\ref{thm_LMV2.6}, we have
\begin{equation}\label{eq_LMV2.6forX_n}
g_{X_n}^*(1)=m(X_n)\cdot\#\BFtors{X_n},
\end{equation}
for every $n\geq0$.
We study the asymptotic behavior of
the $p$-adic valuations of $\#\BFtors{X_n}$.
To this end, we first study $g_{X_n}^*(1)$.
\begin{dfn}\label{dfn_F_alpha}
For a voltage assignment $\alpha:E_X\to\Gamma$,
we define $F_\alpha(T)\in\Lambda$ to be the image of
$$\lim_{u\to1}\frac{\gamma_\alpha(u)}{(u-1)^{r_\alpha}}$$
under the injection \eqref{eq_Serre_embedding}.
\end{dfn}
We denote by $\CG{\Gamma}$
the group of continuous finite-order $\Qbar_p^\times$-valued characters of $\Gamma$.
Recall that $r_\alpha$ and $r_\varphi$ were defined in
Subsection~\ref{Subsection_BF_zeta}.
\begin{lem}\label{lem_stabilization_of_r}
For characters $\varphi, \varphi'\in\CG{\Gamma}$,
the following hold:
\begin{enumerate}
    \item If $\ord(\varphi)=\ord(\varphi')$, then $r_\varphi=r_{\varphi'}$,
    \item If $\ord(\varphi)\geq p^{N(F_\alpha)}$, then
    $r_\varphi=r_\alpha$,
\end{enumerate}
where $N(F_\alpha)$ is as defined in Remark~\ref{rmk_Weierstrass_thm}.
\end{lem}
\begin{proof}
Note that
$$
r_\varphi=\#\{\varepsilon\in\E(\varphi(A_\alpha))\mid\varepsilon=1\}.
$$
If $\varphi,\varphi'\in\CG{\Gamma}$
have the same order, then they are conjugate under $\Gal(\Q(\varphi(\gamma))/\Q)$.
Hence $r_\varphi=r_{\varphi'}$.
Thus, the first assertion follows.

To prove the second assertion,
it suffices to show that 
$$
\lim_{u\to1}\frac{\varphi(\gamma_\alpha(u))}{(u-1)^{r_\alpha}}\ne0.
$$
By considering the image under the embedding \eqref{eq_Serre_embedding},
we see that this is equivalent to showing that
$$
F_\alpha(\varphi(\gamma)-1)\ne0.
$$
Since $\ord(\varphi)\geq p^{N(F_\alpha)}$,
this follows from Remark~\ref{rmk_Weierstrass_thm}.
\end{proof}

Following \cite[Proposition~6.10]{GV25},
we first prove the following proposition.
\begin{prop}\label{prop_g_X_n^*}
There exists an integer $\nu$ such that,
for $n\geq N(F_\alpha)$, 
$$
\ord_p(g_{X_n}^*(1))
=\lambda(F_\alpha)n+\mu(F_\alpha)p^n+\nu.
$$
\end{prop}
\begin{proof}
For a character $\varphi\in\CG{\Gamma}$, we set
$$
\gamma_\alpha^*(1,\varphi):=\lim_{u\to1}
\frac{\varphi(\gamma_\alpha(u))}{(u-1)^{r_\varphi}}.
$$
For simplicity, we set
$N:=N(F_\alpha)$.
Note that by Lemma~\ref{lem_stabilization_of_r},
if $\ord(\varphi)\geq p^N$,
then $\gamma_\alpha^*(1,\varphi)=F_\alpha(\varphi(\gamma)-1)$.
By Theorem~\ref{thm_LMV3.13}, we have
\begin{align*}
g_{X_n}^*(1)&=\prod_{\varphi\in\CG{\Gamma_n}}\gamma_\alpha^*(1,\varphi)\\
&=
\prod_{i=N}^n
\prod_{\substack{\varphi\in\CG{\Gamma_n}\\ \ord(\varphi)=p^i}}
F_\alpha(\varphi(\gamma)-1)
\prod_{i=0}^{N-1}
\prod_{\substack{\varphi\in\CG{\Gamma_n}\\ \ord(\varphi)=p^i}}
\gamma_\alpha^*(1,\varphi).
\end{align*}
Therefore, the result follows from Lemma~\ref{lem_keylemma}.
\end{proof}

Next, we study the asymptotic behavior of
the $p$-adic valuations of $m(X_n)$
in \eqref{eq_LMV2.6forX_n}.
In what follows,
we assume the following.
\begin{asmp}\label{asmp_r_alpha}
We assume that $r_\alpha=0$.
\end{asmp}
Then, we have
$$
F_\alpha(T)=\gamma_\alpha(1).
$$
\begin{prop}\label{prop_m(X_n)}
Put $N:=N(F_\alpha)$ and $r:=r_{X_N}$.
For $n\geq N$, we have
$$
\ord_p(m(X_n))
=r(n-N)+\ord_p(m(X_N)).
$$
\end{prop}
\begin{proof}
By Theorem~\ref{thm_LMV3.13},
we have a decomposition
$$
r_{X_n}=\sum_{\varphi\in\CG{\Gamma_n}}r_\varphi
=\sum_{i=0}^n
\sum_{\substack{\varphi\in\CG{\Gamma_n}\\\ord(\varphi)=p^i}}
r_\varphi.
$$
By Lemma~\ref{lem_stabilization_of_r}(2)
and Assumption~\ref{asmp_r_alpha},
we have $r_{X_n}=r_{X_N}$ for $n\geq N$.
Moreover, since the cover $X_n\to X_N$ is $p^{n-N}$-sheeted,
we can apply Proposition~\ref{prop_exact_seq_of_m(X)}
in the present setting.
Hence, we have
$$
|m(X_n)|=p^{r(n-N)}\cdot|m(X_N)|.
$$
Taking the $p$-adic valuation of both sides yields the result.
\end{proof}
We define Iwasawa $\mu$- and $\lambda$-invariants for
Bowen--Franks groups as follows.
\begin{dfn}\label{dfn_Iw_inv_for_BF}
For any voltage assignment $\alpha:E_X\to\Gamma$,
we set
$$
\muBF(X,\alpha):=\mu(F_\alpha).
$$
Under Assumptions~\ref{asmp_alpha} and~\ref{asmp_r_alpha},
and assuming that $\delta_{X_n}=0$ for all $n\geq0$,
we set
$$
\lambdaBF(X,\alpha):=\lambda(F_\alpha)-r_{X_N},
$$
where $N:=N(F_\alpha)$ is as defined in Remark~\ref{rmk_Weierstrass_thm}.
\end{dfn}
As explained in Remark~\ref{rmk_Zp-cov},
Theorem~\ref{thm_intro_Iwasawa} can be formulated
in the present setting as follows.
\begin{thm}\label{thm_Iwasawa}
Let $X$ be a strongly connected finite digraph and 
let $\alpha:E_X\to\Gamma$ be a voltage assignment
satisfying Assumptions~\ref{asmp_alpha}
and~\ref{asmp_r_alpha}.
Let $X_n:=X(\Gamma_n,\alpha_n)$ be the derived graph
with $\delta_{X_n}=0$
for $n\geq0$.
Then, there exists an integer $\nu$ such that,
for all $n\geq N(F_\alpha)$,
$$
\ord_p(\#\BFtors{X_n})
=\lambdaBF(X,\alpha)\cdot n+\muBF(X,\alpha)\cdot p^n+\nu.
$$
\end{thm}
\begin{proof}
The theorem follows from
\eqref{eq_LMV2.6forX_n} and
Propositions~\ref{prop_g_X_n^*} and \ref{prop_m(X_n)}.
\end{proof}
\subsection{Second proof of the Iwasawa-type formula}\label{Subsection_alg_Iwasawa_proof}%
In this subsection,
we give another proof of Theorem~\ref{thm_Iwasawa}.
More precisely, we construct a digraph-theoretic analogue
of the exact sequence in \cite[Proposition~5.7]{K2610}
and use it to prove the theorem.

We retain the notation and assumptions
of the preceding subsection.
We set
$$
B_\alpha:=I_d-A_\alpha\in M_d(\Lambda)
\quad\text{and}\quad
\Y:=\coker B_\alpha,
$$
where $d=\# V_X$.
By Assumption~\ref{asmp_r_alpha},
$\det B_\alpha=\gamma_\alpha(1)\ne0$.
Hence we have an exact sequence
$$
0\to\Lambda^d\xrightarrow{B_\alpha}\Lambda^d\xrightarrow{\ } \Y\to0
$$
of $\Lambda$-modules.
Note that $\Y$ is a finitely generated torsion $\Lambda$-module.
Thus, we have
\begin{equation}\label{eq_charY}
\charideal(\Y)=(\det B_\alpha)=(F_\alpha),
\end{equation}
where $\charideal(\Y)$ is the characteristic ideal of $\Y$
(see \cite[Definition~5.1]{K2610}).
For each $n>0$,
we set $\omega_n:=(1+T)^{p^n}-1$
and set $\Y_n:=\Y/\omega_n\Y$.
The isomorphism $\Lambda/(\omega_n)\cong\Z_p[\Gamma_n]$
gives
$$
\Y_n
\cong \Z_p[\Gamma_n]\otimes_\Lambda \Y
\cong\Z_p\otimes_\Z\BF(X_n).
$$
In particular, since
$$
A_n:=(\Y_n)_\mathrm{tors}\cong
\Z_p\otimes_\Z\BFtors{X_n},
$$
we obtain
$\ord_p(\# A_n)=\ord_p(\#\BFtors{X_n})$.
We set
$$
\X_n:=\ker(\Y\to \Y_n/A_n).
$$
For each $n>0$, we consider the following diagram:
$$
\begin{tikzcd}[column sep=1.5em, row sep=1.5em]
&&\omega_n \Y\arrow[d]& \X_n\arrow[d] & \\
&0\arrow[r] & \Y\arrow[r,"="]\arrow[d] & \Y\arrow[r]\arrow[d] & 0\\
0\arrow[r] & A_n\arrow[r] & \Y_n\arrow[r]\arrow[d] & \Y_n/A_n\arrow[r] & 0\\
&&0&&.
\end{tikzcd}
$$
Let $N:=N(F_\alpha)$ be as in Remark~\ref{rmk_Weierstrass_thm}.
Note that $\Y_n/A_n$ is a free $\Z_p$-module of
rank $r_{X_n}$.
By Lemma~\ref{lem_stabilization_of_r} and Assumption~\ref{asmp_r_alpha},
the source and target of
the natural map $\Y_n/A_n\to\Y_N/A_N$
are free $\Z_p$-modules of the same rank
for every $n\geq N$.
Since this map is surjective,
it is an isomorphism.
Thus, we may identify $\X_n$ with $\X_N$
in the above diagram.
Set $\X:=\X_N$.
We obtain an exact sequence
\begin{equation}\label{eq_analogue_K2610_Prop5.7}
0\to \omega_n\Y\to\X\to A_n\to0
\end{equation}
for every $n\geq N$.
This is a digraph-theoretic analogue of
the exact sequence in \cite[Proposition~5.7]{K2610}.

Let $M$ be a finitely generated torsion $\Lambda$-module,
and let $F\in\Lambda$ be a generator of its characteristic ideal.
We define the Iwasawa invariants of $M$ by
$$
\lambda(M):=\lambda(F)
\quad\text{and}\quad
\mu(M):=\mu(F).
$$
See \cite[Definition~5.2]{K2610} for details.
By the definition of $\X$, \eqref{eq_charY}, \eqref{eq_analogue_K2610_Prop5.7}, and
Definition~\ref{dfn_Iw_inv_for_BF},
we have
$$
\mu(\omega_n\Y)=\mu(\X)
=\mu(\Y)-\mu(\Y_N/A_N)
=\mu(\Y)=\muBF(X,\alpha)
$$
and
$$
\lambda(\omega_n\Y)=\lambda(\X)
=\lambda(\Y)-\lambda(\Y_N/A_N)
=\lambda(\Y)-r_{X_N}=\lambdaBF(X,\alpha).
$$
Hence, to prove Theorem~\ref{thm_Iwasawa},
it suffices to prove
the following theorem.
\begin{thm}\label{thm_Iwasawa_alg}
We retain the above notation.
Under Assumptions~\ref{asmp_alpha} and~\ref{asmp_r_alpha},
there exists an integer $\nu$ such that,
for $n\geq N(F_\alpha)$,
$$
\ord_p(\#\BFtors{X_n})
=\lambda(\omega_n\Y)\cdot n+\mu(\omega_n\Y)\cdot p^n+\nu.
$$
\end{thm}
\begin{proof}
The result follows by the same argument
as in the proof of \cite[Theorem~5.8]{K2610}.
To apply this argument in our setting,
we check hypotheses (a), (b), and (c)
of that theorem.
\begin{enumerate}
\item[(a)]
This hypothesis is used to obtain the exact sequence
of \cite[Proposition~5.7]{K2610}.
In our setting, we have already established
the corresponding exact sequence~\eqref{eq_analogue_K2610_Prop5.7}.
\item[(b)]
For every $n\geq N$
and every $f\mid F_\alpha$, we have
$$
\lambda(f)\leq\lambda(F_\alpha)<p^{N-1}(p-1)
\leq p^{n-1}(p-1).
$$
Thus, (b) holds.
\item[(c)]
Since $\pd_\Lambda(\Y)\leq1$,
the $\Lambda$-module $\Y$ has no nonzero finite submodules.
Hence 
$\X_\fin\subset\Y_\fin=0$.
Thus, (c) holds.
Here $\pd_\Lambda(\Y)$ denotes the projective dimension
of $\Y$ over $\Lambda$, and
$(-)_\fin$ denotes the maximal finite $\Lambda$-submodule.
\end{enumerate}
\end{proof}
\subsection{An example}\label{Subsection_Iwasawa_example}%
We retain the above notation and set $p=2$.
In this subsection,
we construct a digraph $X$
and a voltage assignment $\alpha$ for which
$\muBF(X,\alpha)=1$, $\lambda(F_\alpha)=2$,
and $r_{X_N}=1$, so $\lambdaBF(X,\alpha)=1$.
We consider the following digraph,
which satisfies Assumption~\ref{asmp_alpha}.
\begin{center}
\begin{tikzpicture}
\fill[white] (0,1) circle(0);
\fill[white] (0,-1) circle(0);
\def\t{48};
\coordinate (A) at (0,0);
\coordinate (B) at (2,0);
\coordinate (C) at (-1,0);
\coordinate (D) at (3,0);
\fill[black] (A) circle (0.08);
\fill[black] (B) circle (0.08);
\draw [thin] (A) to[out=\t, in=180-\t] (B);
\draw [thin] (A) to[out=-\t, in=\t-180] (B);
\draw [thin] (A) to[out=\t+90, in=90] (C);
\draw [thin] (A) to[out=-\t-90, in=-90] (C);
\draw [thin] (B) to[out=90-\t, in=90] (D);
\draw [thin] (B) to[out=\t-90, in=-90] (D);
\def\a{0.433};
\draw [-{Stealth[length=1.7mm]}, thin] (1,\a) to (1.1,\a);
\draw [-{Stealth[length=1.7mm]}, thin] (1,-\a) to (0.9,-\a);
\def\b{-0.995};
\def\c{0.03};
\def\d{-0.003};
\def\e{-0.02};
\draw [-{Stealth[length=1.7mm]}, thin] (\b,0+\c) to (\b,-0.1+\c);
\draw [-{Stealth[length=1.7mm]}, thin] (\d+3,0+\e) to (\d+3,0.1+\e);
\draw (-1,0) node[left]{\scriptsize{$1$}};
\draw (3,0) node[right]{\scriptsize{$1,1$}};
\draw (1,0.4) node[above]{\scriptsize{$1$}};
\draw (1,-0.4) node[below]
{\scriptsize{$1,1,1,1,\gamma,\gamma,\gamma^3,\gamma^3$}};
\end{tikzpicture}
\end{center}
For simplicity, we draw parallel edges
as a single edge.
Each edge $e\in E_X$ is labeled with its voltage $\alpha(e)$.
We set $h(\gamma):=4+2\gamma+2\gamma^3\in\Z[\Gamma]$.
The adjacency matrix for $\alpha$
is given by
$$
A_\alpha=
\begin{pmatrix}
1 & h(\gamma)\\
1 & 2
\end{pmatrix}.
$$
Then we have
$$
\gamma_\alpha(u)=\det
\begin{pmatrix}
1-u & -h(\gamma)u\\
-u & 1-2u
\end{pmatrix}
=1-3u+(2-h(\gamma))u^2
\in\Z[\Gamma][u].
$$
Since
$\gamma_\alpha(1)=-h(\gamma)=-4-2\gamma-2\gamma^3\ne0$,
we have $r_\alpha=0$.
Thus Assumption~\ref{asmp_r_alpha} holds.
Since
$$
-F_\alpha(T)=8+8T+6T^2+2T^3\in\Lambda,
$$
we have $\mu(F_\alpha)=1$ and $\lambda(F_\alpha)=2$
by Definition~\ref{dfn_Iwa_invs}.
It follows that $N:=N(F_\alpha)=3$
as in Remark~\ref{rmk_Weierstrass_thm}.
To determine $r_{X_N}$,
it suffices to compute $r_\varphi$ for characters
$\varphi\in\CG{\Gamma}$ of order at most $p^2$
by Theorem~\ref{thm_LMV3.13} and Lemma~\ref{lem_stabilization_of_r}.
\begin{itemize}
\item If $\ord(\varphi_0)=2^0$, then
$$\varphi_0(\gamma_\alpha(u))
=1-3u+(2-h(1))u^2
=1-3u-6u^2.
$$
Thus, we have $r_{\varphi_0}=0$.
\item If $\ord(\varphi_1)=2^1$, then
$$\varphi_1(\gamma_\alpha(u))
=1-3u+(2-h(-1))u^2
=(1-u)(1-2u).
$$
Thus, we have $r_{\varphi_1}=1$.
\item If $\ord(\varphi_2)=2^2$, then
$$\varphi_2(\gamma_\alpha(u))
=1-3u+(2-h(\sqrt{-1}))u^2
=1-3u-2u^2.
$$
Thus, we have $r_{\varphi_2}=0$.
\end{itemize}
Therefore, we have $r_{X_N}=1$.
By Definition~\ref{dfn_Iw_inv_for_BF},
we obtain 
$$
\muBF(X,\alpha)=1
\quad\text{and}\quad
\lambdaBF(X,\alpha)=2-1=1.
$$
Since $\max\{r_\varphi\mid \ord(\varphi)<p^N\}\leq1$,
the eigenvalue one has algebraic multiplicity
at most one in each character component of $A_\alpha$.
The adjacency matrix $A_{X_n}$ is similar to
the direct sum of
$\varphi(A_\alpha)$ over $\varphi\in\CG{\Gamma_n}$.
Hence $\delta_{X_n}=0$ for all $n\geq0$.
By Theorem~\ref{thm_Iwasawa},
there exists an integer $\nu$ such that,
for all $n\geq3$,
$$
\ord_2(\#\BFtors{X_n})=2^n+n+\nu.
$$

On the other hand,
$\#\BFtors{X_n}$ can also be determined from
the invariant factors of the matrix 
$B_{X_n}:=I_{2p^n}-A_{X_n}$.
For example, we can compute them explicitly for $B_{X_3}$.
We set
$$
D_1=
\begin{pmatrix}
0 & 4\\
1 & 1
\end{pmatrix}
\quad\text{and}\quad
D_2=
\begin{pmatrix}
0 & 2\\
0 & 0
\end{pmatrix}.
$$
Then the matrix $-B_{X_3}\in M_{16}(\Z)$ has the following form:
$$
-B_{X_3}=
\begin{pmatrix}
D_1 &&&&&D_2&&D_2\\
D_2&D_1&&&&&D_2&\\
&D_2&D_1&&&&&D_2\\
D_2&&D_2&D_1&&&&\\
&D_2&&D_2&D_1&&&\\
&&D_2&&D_2&D_1&&\\
&&&D_2&&D_2&D_1&\\
&&&&D_2&&D_2&D_1
\end{pmatrix},
$$
where blank blocks represent $2\times2$ zero matrices.
Computing the Smith normal form of this matrix
gives its invariant factors.
Thus, we obtain
$$
\BF(X_3)\cong\Z\oplus(\Z/2\Z)^5\oplus\Z/6\Z\oplus\Z/48\Z.
$$
Therefore, we have
$\#\BFtors{X_3}=2^{10}\cdot3^2$.
In this case, we have $\nu=-1$.
\section{Kida-type formula}\label{Section_Kida}%
In this section,
we prove an analogue of Kida's formula
for the torsion subgroups of the Bowen--Franks groups.
\subsection{Setting}\label{Subsection_Kida_setting}%
In this subsection,
we describe a digraph analogue of the setting
for Kida's formula for multigraphs
given in \cite{RV25}.
First, we define a pullback of digraphs
following \cite[Section~3]{RV25}.
\begin{dfn}\label{dfn_pullback}
Let $X$, $Y_1$, and $Y_2$ be digraphs. 
We consider a diagram of digraphs:
$$
\begin{tikzcd}
Y_1 \arrow[d, "p_1"]\\
X & Y_2, \arrow[l,"p_2"]
\end{tikzcd}
$$
where $p_1$ and $p_2$ are morphisms of digraphs.
The pullback $Y_1\times_X Y_2$ is the digraph with
the set of vertices
$$
V:=\{(w_1,w_2)\in V_{Y_1}\times V_{Y_2}\mid p_1(w_1)=p_2(w_2)\}
$$
and the set of directed edges
$$
E:=\{(e_1,e_2)\in E_{Y_1}\times E_{Y_2}\mid p_1(e_1)=p_2(e_2)\}.
$$
For each $(e_1,e_2)\in E$, its origin and terminal vertices are
given by 
$$
o(e_1,e_2):=(o(e_1),o(e_2))
\quad\text{and}\quad
t(e_1,e_2):=(t(e_1),t(e_2)).
$$
We also write
$(Y_1\times_XY_2,p_1,p_2)$
for the resulting digraph.
\end{dfn}
\begin{rmk}\label{rmk_props_of_RV25}
The digraph analogues of \cite[Propositions~3.2--3.6 and 3.8]{RV25}
can be proved by the same arguments,
replacing connectedness of multigraphs
with strong connectivity of digraphs.
In the digraph setting, the orientation $S$ is unnecessary.
The unique lifting property needed for these proofs
is established in \cite[Theorem~A.1]{LMV}.
In Proposition~\ref{prop_Kida_setting} below,
$\Gamma_n$ is cyclic, whereas $G$ need not be abelian.
Although \cite[Proposition~3.8]{RV25} is stated for
two abelian groups, its proof does not use commutativity
and applies to our setting.
\end{rmk}
Throughout this section,
we continue to use the notation
from the beginning of Subsection~\ref{Subsection_Zp-cov_Iwainv}.
Let $X$ be a strongly connected finite digraph and 
let $\alpha:E_X\to\Gamma$ be a voltage assignment
satisfying Assumptions~\ref{asmp_alpha}
and~\ref{asmp_r_alpha}.
For each positive integer $n$,
we set $X_n:=X(\Gamma_n,\alpha_n)$.
These strongly connected finite digraphs
form a $\Z_p$-covering:
\begin{equation}\label{eq_Zpcov}
X=X_0\xleftarrow{p_1} X_1\xleftarrow{p_2} X_2\xleftarrow{p_3}\cdots.
\end{equation}
The results in Remark~\ref{rmk_props_of_RV25}
imply the following.
\begin{prop}\label{prop_Kida_setting}
Let $(X_n)_{n\geq0}$ be the $\Z_p$-covering in \eqref{eq_Zpcov}.
Let $f:Y\to X$ be a Galois cover.
For each positive integer $n$,
we denote by $Y_n$
the pullback $(Y\times_X X_n, f, p_1\circ\cdots\circ p_n)$.
Then, for each $n>0$,
we have an isomorphism of digraphs
$$Y_n\cong Y(\Gamma_n,\eta_n),$$
where $\eta_n:=\alpha_n\circ f:E_Y\xrightarrow{f} E_X\to\Gamma_n$
is regarded as a voltage assignment on $Y$.
If $Y=X(G,\beta)$ is a derived graph
for some voltage assignment $\beta:E_X\to G$,
then we also have
$$
Y_n\cong X(G\times\Gamma_n, \beta\times\alpha_n),
$$
where
$\beta\times\alpha_n:E_X\to G\times\Gamma_n$
is the voltage assignment on $X$
defined by
$e\mapsto(\beta(e),\alpha_n(e))$
for each $e\in E_X$.
Moreover,
if $\eta:=\alpha\circ f$ satisfies Assumption~\ref{asmp_alpha},
then the sequence of covers
$$
Y=Y_0\xleftarrow{\pi_1} Y_1\xleftarrow{\pi_2} Y_2\xleftarrow{\pi_3}\cdots
$$
forms a $\Z_p$-covering
of strongly connected finite digraphs.
\end{prop}
For simplicity,
we set $G:=\Gal(Y/X)$, $d:=\# V_X$, and $q=\# G$.
\begin{dfn}\label{dfn_of_gamma_ap_ba}
\begin{itemize}
\item
For a voltage assignment $\eta:=\af:E_Y\to\Gamma$ on $Y$,
we define
$A_\eta\in M_{dq}(\Z[\Gamma])$,
$\gamma_\eta(u)$, and 
$r_\eta$
as in Definition~\ref{dfn_gamma_alpha}.
We define $F_\eta(T)\in\Lambda:=\Z_p[[T]]$,
as in Definition~\ref{dfn_F_alpha}.
\item
For a voltage assignment $\ba:E_X\to G\times\Gamma$ on $X$,
we define $A_\ba$
following Definition~\ref{dfn_gamma_alpha}.
We regard $A_\ba$ as an element of $M_d(\Z[G][\Gamma])$
via the natural isomorphism $\Z[G\times\Gamma]\to\Z[G][\Gamma]$.
\end{itemize}
\end{dfn}
We now restate Theorem~\ref{thm_intro_Kida} in the above setting.
\begin{thm}\label{thm_Kida}
Let $f:Y\to X$ be a Galois cover,
and suppose that
$G:=\Gal(Y/X)$ is a finite $p$-group.
Let $\alpha:E_X\to\Gamma$ be a voltage assignment
satisfying Assumptions~\ref{asmp_alpha} and~\ref{asmp_r_alpha}.
We assume that $\eta:=\alpha\circ f$
satisfies Assumption~\ref{asmp_alpha}.
Consider the setting of Proposition~\ref{prop_Kida_setting}.
We assume that $\delta_{X_n}=\delta_{Y_n}=0$
for all $n\geq0$.
Then, the following assertions hold.
\begin{enumerate}
\item We have
$\muBF(X,\alpha)=0$ if and only if $\muBF(Y,\eta)=0$.
\item 
If the equivalent conditions in (1) hold,
then we have
$$
\lambdaBF(Y,\eta) + r(Y,\eta)
=(\# G)(\lambdaBF(X,\alpha)+r(X,\alpha)),
$$
where we set $r(X,\alpha):=r_{X_{N(F_\alpha)}}$ and 
$r(Y,\eta):=r_{Y_{N(F_\eta)}}$.
\end{enumerate}
\end{thm}
\subsection{Proof of the Kida-type formula}\label{Subsection_Kida_proof}%
To prove Theorem~\ref{thm_Kida},
by Definition~\ref{dfn_Iw_inv_for_BF},
it suffices to show that
$\mu(F_\alpha)=0$ if and only if $\mu(F_\eta)=0$,
and that, when these conditions hold,
we have
$
\lambda(F_\eta)=(\# G)\lambda(F_\alpha).
$
\begin{lem}\label{lem_F_alpha_mid_F_eta}
We have $F_\alpha(T)\mid F_\eta(T)$ in $\Lambda$.
\end{lem}
\begin{proof}
Choose a voltage assignment $\beta:E_X\to G$
such that $Y\cong X(G,\beta)$
over $X$,
and fix such an isomorphism.
Define a $\Lambda$-linear operator
$\A_\ba$ on $\Lambda[G]V_X$ by
$$
\A_\ba(gv)
=\sum_{e\in E_{X,v}^o}\alpha(e)\, g\beta(e)\, t(e)
\qquad
(g\in G,\ v\in V_X).
$$
This operator commutes with the left action of $G$
and is therefore left $\Lambda[G]$-linear.
Let $\A_\alpha$ be the $\Lambda$-linear operator on
$\Lambda V_X$ represented by $A_\alpha$
with respect to the basis $V_X$.
Let $\psi_0:\Lambda[G]V_X\to\Lambda V_X$ be the map
induced by the augmentation map.
It is easy to see that the following diagram commutes.
$$
\begin{tikzcd}
0\arrow[r]&
\ker\psi_0\arrow[r]\arrow[d,"\A_\ba|_{\ker\psi_0}"]&
\Lambda[G]V_X\arrow[r,"\psi_0"]\arrow[d,"\A_\ba"]&
\Lambda V_X\arrow[r]\arrow[d,"\A_\alpha"]&
0\\
0\arrow[r]&
\ker\psi_0\arrow[r]&
\Lambda[G]V_X\arrow[r,"\psi_0"]&
\Lambda V_X\arrow[r]&
0.
\end{tikzcd}
$$
The rows split over $\Lambda$.
Thus, $\ker\psi_0$ is a direct summand of 
$\Lambda[G]V_X\cong\Lambda^{dq}$
and is therefore a free $\Lambda$-module
since $\Lambda$ is local.
Under the identification $\Lambda[G]V_X\cong\Lambda V_Y$,
the matrix of $\A_\ba$ with respect to 
the $\Lambda$-basis $V_Y$ is $A_\eta$.
Thus, for some matrix $C$,
the matrix $A_\eta$
is similar over $\Lambda$
to a matrix of the form
$$
\begin{pmatrix}
D & C\\
O & A_\alpha
\end{pmatrix}
\in M_{dq}(\Lambda),
$$
where $D$ represents $\A_\ba|_{\ker\psi_0}$,
and $O$ is the zero matrix.
It follows that
$$
\gamma_\eta(u)=\det(I_{dq-d}-uD)\cdot\gamma_\alpha(u).
$$
Taking the leading coefficients
in the expansions at $u=1$,
we obtain the result.
\end{proof}
We give a proof of Theorem~\ref{thm_Kida} using 
the following result of Kataoka.
\begin{prop}[{\cite[Proposition~2.1]{K24}}]\label{prop_K24_2.1}%
Let $M$ be a finitely generated $\Lambda[G]$-module.
We set $\Mbar:=\Lambda\otimes_{\Lambda[G]}M$.
\begin{enumerate}
\item 
We have $\mu(M)=0$ if and only if $\mu(\Mbar)=0.$
\item
Suppose $\pd_{\Lambda[G]}(M)\leq1$.
If the equivalent conditions in (1) hold,
then we have
$\lambda(M)=(\# G)\lambda(\Mbar)$.
\end{enumerate}
\end{prop}
\begin{rmk}\label{rmk_K_mu}
In \cite{K24},
for any finitely generated $\Lambda$-module $M$ that
is not torsion,
one sets $\mu(M)=+\infty$.
Thus, $\mu(M)=0$ implies that $M$ is a torsion $\Lambda$-module.
See \cite[Subsection~2.1]{K24} for details.
\end{rmk}
\begin{proof}[Proof of Theorem~\ref{thm_Kida}]
We set
$$
B_\ba:=I_d-A_\ba
\quad\text{and}\quad
B_\eta:=I_{dq}-A_\eta.
$$
These matrices represent the same operator on
$\Lambda[G] V_X\cong\Lambda V_Y$, with respect to bases over
$\Lambda[G]$ and $\Lambda$ respectively.
Therefore, we obtain
$$
M:=\coker B_\ba\cong\coker B_\eta.
$$
We have $\Mbar\cong\coker B_\alpha$.
(This was denoted by $\Y$ 
in Subsection \ref{Subsection_alg_Iwasawa_proof}.)
By Assumption~\ref{asmp_r_alpha},
since $F_\alpha(T)=\det B_\alpha\ne0$,
we have $\charideal(\Mbar)=(F_\alpha(T))$.
Thus, we obtain $\mu(\Mbar)=\mu(F_\alpha)$.

Suppose that $\mu(F_\alpha)=0$.
By Proposition~\ref{prop_K24_2.1}(1),
we have $\mu(M)=0$.
Hence, by Remark~\ref{rmk_K_mu},
the $\Lambda$-module $M\cong\coker B_\eta$
is torsion.
It follows that
$\gamma_\eta(1)=\det B_\eta\ne0$,
and thus $r_\eta=0$.
Therefore, $\mu(F_\eta)=\mu(M)=0$.
The converse follows from Lemma~\ref{lem_F_alpha_mid_F_eta}
and the additivity of the $\mu$-invariant.
This completes the proof of Theorem~\ref{thm_Kida}(1).

Next, suppose that
$\mu(F_\alpha)=\mu(F_\eta)=0$.
As shown above, $r_\eta=0$,
so $B_\eta$ is injective.
Since $B_\eta$ and $B_\ba$ represent the same operator,
$B_\ba$ is also injective.
Hence
$\pd_{\Lambda[G]}(M)\leq1$.
By Proposition~\ref{prop_K24_2.1}(2),
we obtain $\lambda(F_\eta)=(\# G)\lambda(F_\alpha)$.
This establishes Theorem~\ref{thm_Kida}.
\end{proof}

Finally, we state the following special case
of Theorem~\ref{thm_Kida} as a corollary.
Recall the notation from Subsection~\ref{Subsection_m(X)}.
For each $n\geq0$, we set
$$
\K(Y_n):=\ker(\calBF_{Y_n}:\Z V_{Y_n}\to\Z V_{Y_n}).
$$
\begin{cor}\label{cor_Kida}
Under the hypotheses of Theorem~\ref{thm_Kida},
suppose further that $\mu(F_\alpha)=0$.
We set $N:=\max\{N(F_\alpha), N(F_\eta)\}$.
If $\K(Y_n)\otimes_\Z\Q_p$ is a free $\Q_p[G]$-module
for some $n\geq N$,
then we have
$$
\lambdaBF(Y,\eta)=(\# G)\lambdaBF(X,\alpha).
$$
\end{cor}
\begin{proof}
By Theorem~\ref{thm_Kida},
it suffices to show that
$r(Y,\eta)=q\cdot r(X,\alpha)$.
Via the identification $\Z V_{Y_n}\cong\Z[G]V_{X_n}$,
we regard $\K(Y_n)\otimes_\Z\Q_p$ as a $\Q_p[G]$-module.
For each $n\geq N$, let
$\pi_n:Y_n\to Y_N$ be the natural projection.
Then the transfer map $\tr_{\pi_n}$
as in Definition~\ref{dfn_transfer_map}
induces an isomorphism of $\Q_p[G]$-modules
\begin{equation}\label{eq_isom_tr}
W_Y:=\K(Y_N)\otimes_\Z\Q_p\to\K(Y_n)\otimes_\Z\Q_p.
\end{equation}
Indeed, 
both sides have the same dimension over $\Q_p$,
and the map in \eqref{eq_isom_tr} is injective
by \eqref{eq_qid},
since $p^{n-N}$ is invertible in $\Q_p$.
The $G$-equivariance follows from that of $\pi_n$.
Therefore, by assumption,
$W_Y$ is a free $\Q_p[G]$-module.

We also denote by $f$ the map $Y_N\to X_N$
induced by $f$.
Let $\tr_{f,\Q_p}$ denote the base change of $\tr_f$
to $\Q_p$.
We use the same notation for its restriction to
$W_X:=\K(X_N)\otimes_\Z\Q_p$.
Using the identity
$$
tr_f\circ f=\sum_{g\in G}g
$$
and \eqref{eq_qid},
we obtain an isomorphism
$$
\tr_{f,\Q_p}:W_X\xrightarrow{\sim}W_Y^G,
$$
where $W_Y^G$ denotes the subspace of $G$-invariants of $W_Y$.
Its inverse is given by $q^{-1}f_{\Q_p}$.
By assumption, we have
$W_Y\cong(\Q_p[G])^s$
for some nonnegative integer $s$.
Then, we have
$$
r(X,\alpha)
=\dim_{\Q_p}(W_X)
=\dim_{\Q_p}(W_Y^G)
=s.
$$
On the other hand, we have
$$
r(Y,\eta)
=\dim_{\Q_p}(W_Y)
=\dim_{\Q_p}((\Q_p[G])^s)=qs.
$$
This completes the proof.
\end{proof}

\end{document}